\documentclass[preprint,12pt]{elsarticle}
\usepackage{fix-cm}
\usepackage{amssymb,amsmath,amsthm}
\usepackage{caption,subcaption,enumitem}

\newcommand{\defn}{\stackrel{\textrm{\scriptsize def}}{=}}
\newcommand{\smallfrac}{\genfrac{}{}{}1}

\newtheorem{theorem}{Theorem}
\newtheorem{lemma}{Lemma}
\newcounter{assumption}
\newenvironment{assumption}[1][]{\refstepcounter{assumption}\par\noindent\textbf{Assumption~\theassumption.~#1}\itshape}{\par}
\newcounter{example}
\newenvironment{example}[1][]{\refstepcounter{example}\par\noindent\textbf{Example~\theexample.~#1}\rmfamily}{\par\vspace{6pt}}
\newcounter{definition}
\newenvironment{definition}[1][]{\refstepcounter{definition}\par\noindent\textbf{Definition~\thedefinition.~#1}\itshape}{\par}
\newenvironment*{remark}[1][]{\par\noindent\textbf{Remark.~}\rmfamily}{\par\vspace{6pt}}

\begin{document}

\begin{frontmatter}

\title{Existence of persistently oscillatory solutions for a class of bounded confidence models}

\author[label1]{Galane J. Luo}
\ead{g.j.luo@bham.ac.uk}
\address[label1]{School of Mathematics, University of Birmingham, Birmingham B15 2TT, UK}

\begin{abstract}
We prove that a class of bounded confidence models, with certain forms of bound adaptation and egocentric weighting, admit persistently oscillatory solutions. The models are defined by an influence function that controls pairwise weight assignment, and a cut-off function controlling how confidence bounds are adapted to each agent. Using elementary methods, we show that under certain constraints on the control functions, a type of three-cluster initial condition guarantees persistent oscillation of the ``neutral cluster'' while the other two ``extreme clusters'' retain their initial values for all time. In the opinion dynamics context, these persistently oscillatory solutions arise because the neutral cluster sequentially switches between moving towards one extreme cluster under its sole influence, and moving towards the other extreme cluster under unequal influence from both sides. The main theorem is constructive, providing not only sufficient conditions for opinion oscillation but also a systematic method for constructing bounded confidence models with persistently oscillatory solutions. 
\end{abstract}

\end{frontmatter}
\clearpage

\section{Introduction}

Bounded confidence models (BCMs) are a type of nonlinear dynamical system describing multi-agent behaviours.
Originating as models of opinion dynamics \cite{deffuant2000mixing,krause2000discrete,hegselmann2002opinion}, myriad BCMs have been developed to examine temporal patterns of opinions in a variety of contexts, from radicalisation \cite{hegselmann2015opinion} to disinformation \cite{douven2021mis}, from consumer reviews \cite{wan2018opinion} to voting intentions \cite{pilyugin2019opinion}. Beyond opinion dynamics, studies of BCMs have revealed rich mathematical structures relevant to various complex systems including bird flocks, crowd movements, and robotic swarms, allowing ``opinions'' to be interpreted broadly as velocity or internal state in fields such as automation and control \cite{motsch2014heterophilious,gong2023crowd,proskurnikov2018tutorial}. 

In classical (discrete-time and synchronous) BCMs, each agent repeatedly updates their opinion to some weighted arithmetic mean of sufficiently similar opinions, with a similarity threshold called the agent's confidence bound. This setup mimics the socio-psychology of homophily: individuals tend to align themselves with likeminded others
\cite{mcpherson2001birds}. BCMs have proliferated in the past two decades, providing a plethora of variations and extensions, allowing for many ways in which the bounds and weights are assigned. Real-valued models with homogeneous, fixed and symmetric confidence have well-understood convergence properties \cite{blondel2009krause,bhattacharyya2013convergence}, and models with heterogeneous \cite{chen2017opinion}, dynamic \cite{morarescu2010opinion,li2025bounded} or asymmetric confidence \cite{bernardo2022finite} have also yielded rich analytical results relating to cluster formation and  convergence times. Weights on neighbouring opinions are typically assigned via some universal ``influence function'' of pairwise distance, and different assignment protocols have been employed to model sophisticated socio-psychological effects such as stubbornness, inertia and group pressure, enabling novel analyses of opinion convergence \cite{ghaderi2014opinion,chazelle2016inertial,cheng2019opinion}. While the BCM literature contains abundant convergence results, with steady states representing either consensus or fragmented opinion clusters, 
many real-world patterns including voter swings and bird flock motion exhibit long-term oscillation without convergence to any steady state \cite{palermo2024spontaneous,cristiani2021all}. A theory of oscillatory opinion dynamics within the BCM paradigm would strengthen the explanatory power of these models.

Relative to the vastness of the BCM literature, models that admit persistently oscillatory solutions are extremely rare. This scarcity is unsurprising, since convergence is known to follow from a set of weak constraints on the pairwise weights: self-confidence, reciprocity, and non-vanishing positivity \cite{lorenz2005stabilization,blondel2005convergence,moreau2005stability}. 
A model where confidence bounds are adapted to each agent's opinion, such that extreme agents are more stubborn, has been proven to admit periodic solutions under certain parameter regimes \cite{stokes2022extremism}. Some non-standard types of confidence sets, such as unions of intervals, have also been shown to generate opinion oscillation \cite{bernardo2021heterogeneous,zabarianska2024opinion}. 
Finding general conditions under which persistently oscillatory solutions can arise in BCMs remains an open question, as discussed by an influential recent review \cite{bernardo2024bounded}. 

This paper establishes a class of BCMs, with adaptive confidence bounds and a novel egocentric weighting mechanism, that gives rise to persistently oscillatory solutions under a set of constraints. While not resolving the open question about opinion oscillation in generality, we prove an existence result in a specialised category of BCMs, paving the way towards applying these models to real-world dynamics that do not settle in steady states. Definitions are given in Sections \ref{sec:notations} and \ref{sec:model} for persistent oscillation and for the class of BCMs. In Section \ref{sec:results}, we introduce constraints on the functions controlling the weights and bounds, together with constraints on the agents' initial opinions; the main theorem then proves these constraints to be sufficient for some special ``three-cluster'' initial conditions to yield persistent oscillation of the ``neutral cluster''. The proof is technical but elementary, and the theorem itself is constructive, establishing a systematic way to build models and initial conditions with persistently oscillatory solutions, illustrated by a numerical example. Sociological interpretations are discussed in Section \ref{sec:disc}, before conclusions and future outlook are presented.

\section{Definitions} \label{sec:notations}

The following notations will be used throughout.
\begin{itemize}[nolistsep]
\item Positive integers $\mathbb{N}$.
\item Non-negative integers $\mathbb{N}_0$.
\item For $a,b \in \mathbb{N}_0$ with $a \le b$, 
\begin{align}
\mathbb{N}_{a,b} = \{i \in \mathbb{N}_0 : a \le i \le b\}.
\end{align}
\end{itemize}

For fixed $n \in \mathbb{N}$ and varying $t \in \mathbb{N}_0$, the \textit{opinion vector} $X(t) \in \mathbb{R}^n$ encapsulates the opinions $\{ x_i(t) \in \mathbb{R} : i \in \mathbb{N}_{1,n} \}$ of $n$ agents at time $t$. For convenience, we write $X = X(t)$ and $X^+ = X(t+1)$, and generally use the superscript $+$ on any time-dependent quantity to denote its value at the next timestep. We call $\mathbb{R}$ the \textit{opinion space}, and $0$ the \textit{neutral opinion}, as distinct from the ``centric opinion'' to be described later. Let distances in opinion space be measured by the standard Euclidean metric, and the \textit{opinion separation} between agents $i$ and $j$ be denoted by
\begin{align}
d_{ij} = |x_i-x_j|.
\end{align}
Throughout the paper, summations over indices are taken over all permissible values in $\mathbb{N}_{1,n}$ unless otherwise specified. 

To find a class of generalised BCMs that admit persistently oscillatory solutions, which need not be periodic, we first define persistent oscillation in the context of opinion dynamics.

\begin{definition}[Persistent oscillation.] \label{defn:persosc}
We say a real sequence $x(t)$ with $t \in \mathbb{N}_0$ is \textit{persistently oscillatory}, or it undergoes persistent oscillation, if there exist $\tau,\alpha> 0$ and infinitely many indices $t_0 < t_1 < t_2 < \cdots$ in $\mathbb{N}_0$ such that, for all $s \in \mathbb{N}_0$, 
\begin{align}
t_{s+1} - t_s \le \tau/2, \quad (-1)^s \left( x(t_{s+1}) - x(t_s) \right) \ge 2\alpha.
\end{align}
We say the infimum of all such $\tau$ is the generalised period of the persistent oscillation, and the supremum of all such $\alpha$ is the generalised amplitude. 
\end{definition}
Informally, a sequence is persistently oscillatory if it alternately increases and decreases by at least some constant positive amount, taking a bounded number of steps for each increase and each decrease. 
Every non-constant periodic sequence is persistently oscillatory.
Some sequences are persistently oscillatory but not periodic, for example, $x(t) = \cos(t)$, and $x(t) = (t+2)/2$ for even $t$ and $(t-1)/2$ for odd $t$, i.e., $(x(t))_{t \in \mathbb{N}_0} = (1,0,2,1,3,2,\ldots)$. 
Every persistently oscillatory sequence is non-convergent; indeed, 
if $x(t)$ is persistently oscillatory then there are infinitely many pairs $t_s < t_{s+1}$ such that
$|x(t_{s+1}) - x(t_s)| \ge 2\alpha > 0$, so the sequence is not Cauchy, and therefore not convergent. 

\section{Egocentric adaptive bounded confidence models} \label{sec:model}

We describe in this section a general class of ``egocentric adaptive bounded confidence models'' (EABCMs). 
As we will detail below, key features of EABCMs are that an agent's ``self-confidence'' can be larger than their confidence in another agent even if their opinions are identical (egocentrism), and that the confidence bound of each agent depends on the ``extremeness'' of their opinion (adaptiveness). 

Let all agents update their opinions synchronously according to
\begin{align}
X^+ = A(X) X, \label{eq:dyn}
\end{align}
for some \textit{update matrix} $A \in \mathbb{R}^{n \times n}$. Let the matrix entries be
\begin{align}
\quad a_{ij} = \begin{cases}  g(d_{ij}) / |S_i|, & j \neq i \text{ and } d_{ij} \le h(|x_i|), \\ 0, & j \neq i \text{ and } d_{ij} > h(|x_i|), \\ 1 - \sum_{j \neq i} a_{ij}, & j = i, \end{cases} \label{eq:aij}
\end{align}
for some 
\textit{influence function},
\begin{align}
g: [0,\infty) \to (0,1],
\end{align}
and some \textit{cut-off function},
\begin{align}
h: [0,\infty) \to [0,\infty),
\end{align}
with 
\begin{align}
S_i = \{j : d_{ij} \le h(|x_i|)\}. \label{eq:Si}
\end{align}
Note that $|S_i| \ge 1$, since $d_{ii} = 0$ is guaranteed to be no larger than $h(|x_i|)$. 

The confidence bound of agent $i$ is $h(|x_i|)$, while $S_i$ is the index set of agents within that confidence bound. Each confidence bound is adapted to the agent so that its value depends only on the difference between the agent's opinion and $0$, which is modelled as the neutral position. This difference is a model of the opinion's extremeness, and this modelling choice means the system lacks translational invariance. Equation \eqref{eq:aij} guarantees that $A$ is row-stochastic: all entries are non-negative and every row sums to $1$. 
Thus, $x^+_i$ is a weighted arithmetic mean (or convex combination) of $\{ x_j : j \in S_i \}$ with weights (or coefficients) $a_{ij}$. The self-weight $a_{ii}$ may be different from $a_{ij}$ even if agent $j \neq i$ holds the same opinion as agent $i$. Indeed, the condition $g(x) \le 1$ for all $x$ gives the self-weight, $a_{ii}$, a positive lower bound, due to all other weights having the same upper bound:
\begin{align}
a_{ij} \le \frac{1}{|S_i|} \le a_{ii}  \quad \text{for all } j \neq i . \label{eq:selfw}
\end{align}
This dominance of self-weight reflects a sort of egocentrism: the self is treated differently than others even when opinions are identical. 
In contrast, an alternative assignment of weights, $a_{ij} = g(d_{ij}) / \sum_{k \in S_i} g(d_{ik})$ whenever $d_{ij} \le h(|x_i|)$, would force the self and others to be treated as indistinguishable whenever opinions are identical; this alternative assignment protocol is discussed further in Section \ref{sec:disc}. We may say ``agent $i$ hears agent $j$ (or opinion $x_j$)'', or ``agent $j$ (or opinion $x_j$) influences agent $i$'', when $d_{ij} \le h(|x_i|)$. 
If $h(|x_i|) = 0$, then $i$ hears $i$ and everyone else holding the same opinion as $i$.

It is useful to note an equivalent form of the opinion update equation \eqref{eq:dyn}:
\begin{align}
x_i^+ = x_i + \sum_{j \neq i}  (x_j - x_i) a_{ij}, \label{eq:dyn-eqv}
\end{align}
which 
invites an interpretation alternative to ``repeated weighted averaging'': each agent's opinion change at each timestep equals some generalised weighted sum (where weights do not sum to 1) of pairwise differences to all other agents. The equivalence between \eqref{eq:dyn} and \eqref{eq:dyn-eqv} holds whenever the update matrix is row-stochastic, regardless of how the weights are assigned.

Equations \eqref{eq:dyn}--\eqref{eq:Si} constitute the class of models that we call EABCMs, whose oscillatory solutions are the focus of this paper. A model is particularised whenever the control functions $g$ and $h$ are chosen. EABCMs are a variation on Chazelle and Wang's inertial model, where weights assigned to agents who influence $i$ are $a_{ij} = \lambda_i / |S_i|$ for some $\lambda_i(t) \in [0,1]$ and $a_{ii} = 1-\sum_{j \neq i} a_{ij}$ \cite{chazelle2016inertial}. Choosing $g(x) = \lambda \in [0,1]$ and $h(x) = 1$ particularises EABCMs to the special case of the Chazelle-Wang model with a homogeneous, constant closed-mindedness.
Two other instances of EABCMs are noteworthy. Choosing
$g_\text{HK}(x) = 1$ and $h_\text{HK}(x) = 1$
yields the foundational Hegselmann-Krause (HK) model with a homogeneous confidence bound normalised to 1; solutions are guaranteed to converge to either a global consensus opinion or fragmented opinion clusters \cite{krause2000discrete,hegselmann2002opinion}. 
The choices $g_\text{SL}(x) = (1+x^2)^{-1/2}$ and $h_\text{SL}(x) = g_\text{SL}^{-1} (1 - \beta e^{-\alpha x})$,
for constant parameters $\alpha >0 $ and $\beta \in (0,1)$, specify the Stokes-Luo model with adaptive bounds, which has been proven to admit periodic solutions under certain constraints on the initial condition \cite{stokes2022extremism}.\footnote{Strictly speaking, in the original model, agents on the boundary of confidence do not exert influence; here, they do. 
}

\section{Main results} \label{sec:results}

To improve the sociological realism of the class of models, we impose the following constraint. 
\begin{assumption} \label{as1}
The influence function $g$ is decreasing: $g(y) \le g(x)$ for $0 \le x < y$. 
\end{assumption}

Assumption \ref{as1} ensures that pairwise influence does not increase when opinion separation increases.
We define the \textit{displacement function}, 
\begin{align}
f: [0,\infty) \to [0,\infty) , \quad f(x) = xg(x), \label{eq:f}
\end{align}
which has the property 
\begin{align}
0 < f(x) \le x \quad \text{for } x > 0. \label{eq:fprop0}
\end{align}
For a given pairwise influence $g(d_{ij})$, the displacement function determines the amount of opinion change that agent $i$ undergoes due to the opinion $x_j$, via the term $(x_j - x_i)a_{ij}  = \pm f(d_{ij}) / |S_i|$ in \eqref{eq:dyn-eqv}.

Some further properties of $f$ follow from Assumption \ref{as1}. First, if $x,y \ge 0$ then $f(x+y) = xg(x+y) + yg(x+y) \le xg(x) + yg(y) $, and so $f$ is subadditve: 
\begin{align}
f(x+y) \le f(x) + f(y) \le x+y \quad \text{for } x,y \ge 0, \label{eq:fprop}
\end{align}
where the second inequality follows from \eqref{eq:fprop0}. Second, 
by \eqref{eq:fprop}, if $0 \le x < y$ then $f(y-x+x) \le f(y-x)+f(x)$, and so 
\begin{align}
&f(y) - f(x) \le f(y - x)  \le y-x \quad \text{for } 0 \le x < y. \label{eq:fprop1}
\end{align}
Finally, \eqref{eq:fprop1} implies 
\begin{align}
f(y) - y \le f(x) - x \quad \text{for } 0 \le x < y, \label{eq:fprop2}
\end{align}
i.e., $f(x) - x$ is decreasing for $x \ge 0$. 

Now we impose some constraints on the cut-off function $h$.
\begin{assumption} \label{as2}
The cut-off function $h$ is continuous and decreasing on $[0,\infty)$: $h(y) \le h(x)$ for $0 \le x < y $. Moreover, there uniquely exists $P > 0$ such that $h(x) + x$ is strictly decreasing for $x \in [0,P]$ and strictly increasing for $x \in [P,\infty)$.  
\end{assumption}

It follows from Assumption \ref{as2} that 
\begin{align}
h(0) > h(P)+P > 0, \quad h(0) > h(x) \text{ for } x > 0, 
\label{eq:P}
\end{align}
and for all real $a$, the equation $h(x) = a-x$ has at most two distinct solutions in $[0,a]$. This fact is relevant for the sociological realism of the model, because if $a$ is the opinion held fixed by some agent, then another agent moving their opinion monotonically away from $0$ towards $a$ may switch from hearing $a$ to not hearing $a$, or vice versa, at most twice. For example, if $0 \le a \le h(0)$, then an agent with opinion $0$ hears $a$. Suppose $h(x) = a-x$ has two distinct solutions, $0 \le x_1<x_2 \le a$. If the agent moves monotonically from $0$ towards $a$, they stop hearing $a$ when their opinion value exceeds $x_1$, then starts hearing $a$ again when reaching $x_2$. At $x_1$, the agent's confidence interval is so small that $a$ falls on the boundary; at $x_2$, the agent is close enough to $a$ that influence is re-established, despite the small confidence interval. If more solutions to $h(x) = a-x$ exist, then the moving agent in our imaginary scenario could stop and start hearing $a$ more than twice; the more switches occur, the more difficult it is to justify as realistic behaviour. 

We now begin to consider systems of agents evolving their opinions under the control functions $g$ and $h$. First, we introduce the following assumption on the opinion values of ``extreme'' agents.
\begin{assumption} \label{as3} 
At time $t=0$, some agents in the population have opinion $L<0$ and some have opinion $R>0$, with $|L| \neq R$, giving 
\begin{align}
C \defn (R+L)/2 \neq 0.
\end{align}
The values $L,R,C$ obey
\begin{align}
&\max\{ |L|, R \} \le 3 \min\{ |L|, R \}, \quad \max\{|L|,R\} < h(0), \\
&|C| \le P, \quad h(|C|) < (R - L)/2,  \label{eq:LRC}
\end{align}
with $P$ defined by Assumption \ref{as2}. 
\end{assumption}

To see that functions satisfying Assumption \ref{as2} and  initial conditions satisfying Assumption \ref{as3} co-exist, note the following example. 
\begin{example} \label{ex1}
Let $h(x) = 1-3x$ for $x \in [0,1/3]$  and $h(x) = 0$ for $x > 1/3$, so that $P = 1/3$. Then, let $R = 3/4 < h(0)$ and $L = -3/8$, so that $R \le 3|L|$, $C = 3/16 < P$, and $h(3/16) = 7/16 < (R-L)/2 = 9/16$.
\end{example}

The following lemma establishes some key stepping stones towards the main theorem.
\begin{lemma} \label{lemma1}
For any system of the form \eqref{eq:dyn}--\eqref{eq:Si} satisfying Assumptions \ref{as1}--\ref{as3}, 
there exist a unique $B$ strictly between $0$ and $C$, a unique $B'$ strictly between $0$ and $-C$, and a unique $B''$ strictly between $B$ and $C$, such that:
\begin{itemize}[nolistsep]
\item agents with opinions between $B'$ and $B$, including both $B'$ and $B$, hear both opinions $L$ and $R$;
\item agents with opinions between $B$ and $B''$, including $B''$ but not $B$, hear only one of $L$ or $R$, whichever is closer to 0;
\item agents with opinions between $B''$ and $C$, including $C$ but not $B''$, hear neither $L$ nor $R$.
\end{itemize}
Moreover, there exists a unique $Q \in (0,h(0))$ such that 
\begin{align}
h(Q) - Q = -|B'|, \label{eq:Q}
\end{align}
and if $\min\{|L|,R\} > Q$, then any agent with opinion $L$ or $R$ does not hear any opinion between $B'$ and $C$, including both $B'$ and $C$. Finally, 
\begin{align}
0 < h(Q) < h(0). \label{eq:hQ}
\end{align}
\end{lemma}

\begin{proof}
Assume $R > |L|$, so $C>0$ and we seek $-C < B' < 0 < B < B'' < C$ with the desired properties.
Since $h(x) - (R-x)$ is strictly decreasing and continuous for $x \in [0,P]$, with $C \le P$, $h(0) > R$ and $h(C) < \smallfrac{R-L}{2} = R-C$, we have
\begin{align}
\exists ! B \in (0,C) : h(B) = R-B. \label{eq:B}
\end{align}
Since $h(|x|) - (R-x)$ is strictly increasing and continuous for $x \le 0$, with $h(0) > R$ and $h(|-C|) < (R-L)/2 < (R+R)/2 = R < R-(-C)$, we have 
\begin{align}
\exists ! B' \in (-C, 0) : h(|B'|) = R-B'. \label{eq:B'}
\end{align}
For all $x \in [B',B]$, we have $h(|x|) \ge R-x > R - C = C-L >  x-L > -C-L = (-R-3L)/2 \ge 0$, and therefore any agent with opinion in $[B',B]$ hears both opinions $L$ and $R$.  
Since $h(x) - (x-L)$ is strictly decreasing and continuous for $x \ge 0$, with $h(B) - (B-L) = (R-B) - (B-L) = 2 (C-B) > 0$ and $h(C) - (C-L) = h(C) - (R-L)/2 < 0$, we have
\begin{align}
\exists ! B'' \in (B,C) :  h(B'') = B''-L. \label{eq:B''}
\end{align}
For all $x \in (B,B'']$, we have $0 < B-L< x-L \le h(x) < R-x$,  and for all $x \in (B'',C]$, we have $h(x) < x-L < R - x$ with $x-L > B'' - L > B'' > 0$. Thus,  any agent in $(B,B'']$ hears $L$ but not $R$, and any agent in $(B'',C]$ hears neither $L$ nor $R$. 

The above argument can be readily adapted to show that when $R<|L|$, there exist unique $B,B',B''$ with $-C > B' > 0 > B > B'' > C$ satisfying the desired properties. The key steps in the adapted argument are analogous to \eqref{eq:B}--\eqref{eq:B''}: there is a unique $B \in (C,0)$ such that $h(|B|) = B-L$, a unique $B' \in (0,-C)$ such that $h(B') = B'-L$, and a unique $B'' \in (C,B)$ such that $h(|B''|) = R-B''$.

The following point holds regardless of whether $R>|L|$ or $R<|L|$. Since $h(x) - x$ is strictly decreasing and continuous for $x \ge 0$, diverging to $-\infty$ as $x \to \infty$ with $h(0) > 0 > -|B'|$, there must be a unique $Q > 0$ such that $h(Q) - Q = -|B'|$. To show $Q < h(0)$, consider that either $Q<P$, which implies $Q<h(P)+P<h(0)$ (see equation \ref{eq:P}), or $Q \ge P$, in which case $Q < Q - |B'| + |C| \le Q - |B'| + P = h(Q) + P \le h(P) + P < h(0)$. For the rest of the proof, it is useful to note that 
\begin{align}
h(x) > x-|B'| \text{ for } x < Q, \quad h(x) < x-|B'| \text{ for } x > Q. \label{eq:Q2}
\end{align}

Next, assume $R > |L| > Q$. For all $x \ge B'$, we have $0 \le h(|L|) < |L|-|B'| = |L|+B' \le x-L$;
for all $x \le C$, we have $0 \le h(R) \le (h(R)+h(|L|))/{2} < (R+|L|)/{2} - |B'| < (R+|L|)/2 = R-C \le R - x$. Therefore, any agent with opinion $L$ hears no opinion $x \ge B'$, while any agent with opinion $R$ hears no opinion $x \le C$, and so any agent with opinion $L$ or $R$ hears no opinion in $[B',C]$. 

Assume $|L| > R > Q$. Then $0 \le h(R) < R-B' \le R-x$ for all $x \le B'$, 
and $0 \le h(|L|) \le (h(R)+h(|L|))/{2} < (R+|L|)/{2} - |B'| < (R+|L|)/2 = C-L \le x - L$ for all $x \ge C$. Thus, any agent with opinion $L$ or $R$ hears no opinion in $[C,B']$. 

Finally, \eqref{eq:P} and $Q > 0$ imply $h(0) > h(Q)$, and $h(Q) > 0$ is proven as follows: $h(|B'|) = R-B' > 0$ if $B' < 0$ and $h(|B'|) = B'-L > 0$ if $B' > 0$, so $h(|B'|) - |B'| > - |B'|$, then \eqref{eq:Q2} implies $|B'| < Q$ and hence $h(Q) = Q-|B'| > 0$.
\end{proof}

We make the following final assumption about the model.  
\begin{assumption} \label{as4}
The displacement function $f(x)$ is strictly increasing for $x \in (h(Q),h(0))$, where $Q$ is defined in Lemma \ref{lemma1}, 
and
\begin{align}
d &\defn \sup_{h(Q)< x < y < h(0)} \frac{f(y) - f(x)}{y-x} < 1, \label{eq:defnA}
\\
D &\defn \frac{B''-B}{C-B'} \ge d. \label{eq:CB}
\end{align}
\end{assumption} 

Note that $d > 0$ by definition, and we have imposed an upper bound on how steeply $f$ can increase on the interval $(h(Q),h(0))$. 
We also have $D < 1$ by definition, and \eqref{eq:CB} imposes a lower bound on $D$. Moreover, it follows from \eqref{eq:defnA} that 
$f(x) - Dx$ is decreasing for $x \in (h(Q),h(0))$: for all $x,y$ with $h(Q) < x < y < h(0)$, we have $(f(y) - Dy) - (f(x)-Dx) = (f(y)-f(x)) - D(y-x) \le (d-D) (y-x) \le 0$. 
Recall that Assumption \ref{as1} implied $f(x) - x$ is decreasing for $x \ge 0$, and here we have imposed a stronger condition for $x \in (h(Q),h(0))$.
To see that Assumption \ref{as4} is compatible with the previous assumptions, consider the following extension to Example \ref{ex1}. 
\begin{example} \label{ex2}
Let $h$, $L$ and $R$ be as given in Example \ref{ex1}, so that $B = 1/8$, $B' = -1/16$, and $B'' = 5/32$, $C = 3/16$, $D = 1/8$, and $Q = 17/64$. Note that we have $\min \{|L|,R\} > Q$, as required by Lemma \ref{lemma1}. Let $g(x) = D$ for all $x$, then $f(x) = Dx$ is strictly increasing on $(h(Q),h(0))$ with $d = D$, satisfying Assumption \ref{as4}.
\end{example}

We are now ready to state and prove our existence theorem for persistently oscillatory solutions in EABCMs. 

\begin{theorem}[Main result] \label{theorem1}
We say a set of agents are a cluster at time $t$ if all of their opinions are identical at time $t$, and two clusters are distinct if their opinions are distinct. For any system of the form \eqref{eq:dyn}--\eqref{eq:Si} satisfying Assumptions \ref{as1}--\ref{as4}, if the number of agents is sufficiently large and there exist $R,L,Q$ (as defined in Assumption \ref{as3} and Lemma \ref{lemma1}) such that $R > |L| > Q$, then there exists a partition of the agents into three pairwise-distinct clusters at $t=0$, such that they remain pairwise-distinct clusters for all $t \ge 0$ and exactly one cluster's opinion is persistently oscillatory in the sense of Definition  \ref{defn:persosc}. 

In particular, we can make two sets of $\ell,r \in \mathbb{N}$ agents 
have initial opinions $L$ and $R$ respectively, such that $R>|L| > Q$ and $n - \ell - r \in \mathbb{N}$, make the remaining $m = n - \ell - r$ agents 
have initial opinion  $x_0 \in (B',B'']$, which is a subset of $(L,R)$ by Lemma \ref{lemma1},
and make $L,R,\ell,r,m$ obey
\begin{align}
\frac{(R-L)(r-\ell)}{2m} &\le B''-B, \label{eq:rlRL0} \\
rf(R-B) &> \ell f(B-L), \label{eq:rlRL} \\
m(B-B') &\ge \ell(B'-L), \label{eq:LB} 
\end{align}
where $B,B',B''$ are defined in Lemma \ref{lemma1}; then, the extreme clusters of agents with initial opinions $L$ and $R$ will retain their initial opinions for all time:
\begin{align}
x_i (t) = L \text{ for all } t \text{ if } x_i(0) = L, \quad x_i (t) = R \text{ for all } t \text{ if } x_i(0) = R,
\end{align}
while the neutral cluster of agents with initial opinion $x_0 \in (B',B'']$ will be persistently oscillatory in the sense of Definition \ref{defn:persosc}. 
\end{theorem}

\begin{remark}
Any system of the form \eqref{eq:dyn}--\eqref{eq:Si} is reflectively symmetric about the origin: whenever $x_i(t)$ is a solution for $i \in \mathbb{N}_{1,n}$ and $t \in \mathbb{N}_0$, so is $-x_i(t)$. This fact allows models and initial conditions to be constructed with $|L| > R > Q$ (as opposed to the $R > |L| > Q$ constraint imposed by Theorem \ref{theorem1}), so that the neutral cluster persistently oscillates in some interval between $L$ and $R$. 
\end{remark}

\begin{proof}
Whenever two agents hold an identical opinion at some time, they must undergo identical opinion evolutions for all subsequent times, because their dynamics are controlled by universal influence and cut-off functions, $g$ and $h$. Thus, any cluster formed at time $t$ will remain a cluster for all times greater than $t$. Let $g$ and $h$ be fixed so that Assumptions \ref{as1}--\ref{as2} hold. Let $L$ and $R$ be fixed so that $R > |L| > Q$ and Assumption \ref{as3} holds, with $Q$ defined by Lemma \ref{lemma1}. 
Now, \eqref{eq:rlRL0} holds whenever $\ell = r$.  Moreover, since $h(0) > R-B > B-L > B'+Q = h(Q) > 0$, and $f(x)$ is strictly increasing for $x \in (h(Q),h(0))$,
we have $f(R-B) > f(B-L) > 0$, and so \eqref{eq:rlRL} also holds whenever $\ell = r$.  Indeed, for any $f$ satisfying Assumption \ref{as4} and any values $L,R,B,B',B''$, inequalities \eqref{eq:rlRL0}--\eqref{eq:LB} hold for sufficiently large $n$ and $\ell = r$, $m = n - 2$. 
Let $n \ge 3$ be sufficiently large so that \eqref{eq:rlRL0}--\eqref{eq:LB} have solutions. By 
Lemma \ref{lemma1}, if the neutral cluster's opinion remains bounded in $[B',C]$ for $t \ge 0$, then the extreme clusters' opinions will remain stationary at $L$ and $R$ for all time, since each of them will hear nobody but their own cluster. The proof strategy is to show that the neutral cluster will indeed remain in $[B',C] \subset (L,R)$, and switch between hearing both $L$ and $R$, in which case the neutral opinion will move towards $R$, and hearing only $L$, moving towards $L$. The amount of movement per timestep will be shown to have a positive lower bound. 

Let us consider the movement of the neutral cluster given initial opinion $x_0 \in (B',B''] \subset [B',C]$. Without loss of generality, label agents $i \in J_L = \{1,\ldots,\ell\}$ the \textit{left cluster}, agents $i \in J_R = \{n-r+1,\ldots,n\}$ the \textit{right cluster}, and  agents $i \in J_0 = \{\ell+1,\ldots,n-r\}$ the \textit{neutral cluster}.
Let $j \in J_0$ be fixed, so that the opinion evolution of every agent in the neutral cluster is $x_j(t)$ with $x_j(0) = x_0$. 
Let $t \ge 0$ be fixed and $x_j = x_j(t)$, $x_j^+ = x_j(t+1)$. We will consider the cases $x_j \in (B',B]$ and $ x_j \in (B,B'']$ in turn. The point $B'$ is excluded from the permissible $x_0$ values for technical reasons that will be explained at the end of the two cases.

In the first case, $x_j \in (B',B]$, the neutral cluster hears both the left and right clusters, by Lemma \ref{lemma1}, and therefore hears everybody in the population. We have 
\begin{align}
h(0) &> h(|B'|) = R-B' > R-x_j \ge R-B > R-C = C-L \nonumber \\
&> B-L \ge x_j-L > B'-L >  B' + Q = Q - |B'| = h(Q) > 0, \label{eq:proof-int1}
\end{align}
and so $f(R-x_j) \ge f(R-B)$ and $f(x_j - L) \le f(B-L)$. Thus,
\begin{align}
x_j^+ - x_j &= \frac{rf(R-x_j) - \ell f(x_j-L)}{n} \ge \frac{rf(R-B) - \ell f(B-L)}{n} \defn \varepsilon > 0 , \label{eq:xjplus1}
\end{align}
where $\varepsilon > 0$ due to \eqref{eq:rlRL}.
Therefore, when the neutral cluster hears both extreme clusters, it must move to the right by at least some positive amount $\varepsilon$, whose value is fixed upon prescription of $L,R,\ell,r,n,f$ and $h$ (and hence $B$). Moreover, with
\begin{align}
\Delta \defn \smallfrac{R-L}{2} = C - L > C + Q > C - B' > \delta \defn C-x_j \ge C-B > 0, \label{eq:Delta}
\end{align}
we have $\Delta + \delta = R-x_j$ and $\Delta - \delta = x_j - L$, and hence
\begin{align}
x_j^+ - x_j 
&= \left( f(\Delta+ \delta) - f(\Delta- \delta) \right) \frac{r+\ell}{2n}  + \left( f(R-x_j) + f(x_j-L) \right) \frac{r-\ell}{2n}.
\end{align}
Since $f(x) - Dx$ is decreasing for $ x \in (h(Q),h(0))$, where $D$ is defined by \eqref{eq:CB}, and since \eqref{eq:proof-int1} implies 
$h(0) > R-x_j = \Delta+\delta > \Delta-\delta = x_j-L > h(Q)$, 
we have $\left( f(\Delta+ \delta) - D(\Delta+\delta) \right) - \left( f(\Delta- \delta) - D(\Delta-\delta) \right) \le 0$ and hence $f(\Delta+ \delta) - f(\Delta- \delta) \le 2 D \delta$. Therefore, using \eqref{eq:fprop0}, \eqref{eq:rlRL} and \eqref{eq:CB}, we have that if $r \ge \ell$, then
\begin{align}
x_j^+ &\le x_j + D\delta \frac{r+\ell}{n} + (R-L) \frac{r-\ell}{2n} \nonumber \\
&\le x_j + D(C-B') \frac{r+\ell}{n} + (B''-B) \frac{ m}{n} \nonumber \\
&= x_j + (B''-B) \frac{r+\ell+m}{n} \nonumber \\
& \le B + (B''-B) = B'', \label{eq:xjplus2}
\end{align}
and if $r < \ell$, then 
\begin{align}
x_j^+ &\le x_j + D\delta \frac{r+\ell}{n} \le x_j + (B''-B) \frac{r+\ell}{n} < B''. \label{eq:xjplus2.5}
\end{align}
Equations \eqref{eq:xjplus1} and \eqref{eq:xjplus2}--\eqref{eq:xjplus2.5} together imply that if at any time $t$ the neutral cluster's opinion $x_j \in (B',B]$, then the cluster will move to the right at each subsequent timestep until some $t' > t$ at which $x_j(t') \in (B,B'']$. The number of steps taken will be at most $\lfloor (B''-B')/\varepsilon \rfloor$, with $\lfloor x \rfloor$ being the largest integer $i \le x$. By construction, we have $\varepsilon \le x_j^+ - x_j < B'' - B'$, so $\lfloor (B''-B')/\varepsilon \rfloor \ge 1$ and the upper bound on the number of steps is well-defined. Note that if $x_j = B'$, some inequalities in \eqref{eq:proof-int1} and \eqref{eq:Delta} would lose their strictness, but \eqref{eq:xjplus1} and \eqref{eq:xjplus2}--\eqref{eq:xjplus2.5} would still hold. It will later be explained why we chose to exclude the point $B'$. 

In the second case, $x_j \in (B,B'']$, the neutral cluster only hears the left cluster, by Lemma \ref{lemma1}. Since $0 < h(Q) = Q-|B'| < B'-L < B-L < x_j-L \le B''-L = h(B'') < h(0)$, and $f$ is strictly increasing on $(h(Q),h(0))$, we have
\begin{align}
x_j^+ - x_j &= - \frac{\ell f(x_j-L)}{\ell + m} < - \frac{\ell f(B-L)}{\ell + m} \defn -\varepsilon' < 0, \label{eq:xjplus3}
\end{align}
meaning the cluster's amount of movement to the left must exceed some positive $\varepsilon' $ whose value is fixed upon prescription of $L, R, \ell, m, f$ and $h$ (and hence $B$). Moreover, since $f(x_j - L) \le x_j - L$, we have
\begin{align}
x_j^+ \ge x_j -  \frac{\ell (x_j-L)}{\ell + m} = x_j \frac{m}{\ell+m}  + L \frac{\ell}{\ell+m} > \frac{Bm + L\ell}{\ell+m}  \ge B', \label{eq:xjplus4}
\end{align}
due to \eqref{eq:LB}. Equations \eqref{eq:xjplus3} and \eqref{eq:xjplus4} together imply that if at any time $t$ the neutral cluster's opinion $x_j \in (B,B'']$, then the cluster will move to the left at each subsequent timestep until some $t' > t$ at which $x_j(t') \in (B',B]$. The number of steps taken will be at most $\lfloor (B''-B')/\varepsilon' \rfloor $. 
By construction, we have $\varepsilon' < x_j - x_j^+ < B'' - B'$, so $\lfloor (B''-B')/\varepsilon' \rfloor \ge 1$ and the upper bound on the number of steps is well-defined. 
Here we note why we excluded the point $B'$ from the permissible $x_j$ values. If $x_j = B'$, it would move to some value in $(B,B'']$ at some later time but it cannot then return to $B'$ afterwards, as it can only return to the interval $(B',B]$. Removing $B'$ allows the proof of oscillation to proceed inductively, with $x_j \in (B',B]$ as the base case.

We have shown that the neutral cluster with initial opinion $x_0 \in (B',B'']$ has opinion bounded in $(B',B''] \subset [B',C]$ for all time, attaining values in $(B',B]$ infinitely many times, and also values in $(B,B'']$ infinitely many times. By Lemma \ref{lemma1}, boundedness by $[B',C]$ makes the left and right clusters retain their initial opinions $L$ and $R$, respectively, for all time. 
Moreover, with 
\begin{align}
T \defn \max\{\lfloor (B''-B')/\varepsilon \rfloor,\lfloor (B''-B')/\varepsilon' \rfloor \} \ge 1,
\end{align}
we have also shown: 
\begin{itemize}[nolistsep]
\item if $x_j(t) \in (B',B]$ for some $t \ge 0$, then there are infinitely many times $t = t_0 < t_1 < t_2 < \cdots$ such that  $(-1)^s (x(t_{s+1}) - x(t_s)) \ge \min \{\varepsilon, \varepsilon' \}$ and $t_{s+1} - t_s \le T $ for all $s \in \mathbb{N}_0$;
\item if $x_j(t) \in (B,B'']$ for some $t \ge 0$, then there is some $t_0 > t$ such that $x_j(t_0) \in (B',B]$, and infinitely many times $t_0 < t_1 < t_2 < \cdots$ such that  $(-1)^s (x(t_{s+1}) - x(t_s)) \ge \min \{\varepsilon, \varepsilon' \}$ and $t_{s+1} - t_s \le T $ for all $s \in \mathbb{N}_0$.
\end{itemize}
By Definition \ref{defn:persosc}, $x_j(t)$ is persistently oscillatory with generalised period $\bar{\tau} \le 2T$ and generalised amplitude $\bar{\alpha} \ge \min\{\varepsilon,\varepsilon'\} / 2$.
\end{proof}

\begin{remark} 
Inequalities \eqref{eq:rlRL0} and \eqref{eq:rlRL} impose an upper and a lower bound, respectively, on $r$ relative to $\ell$, so the combined effect is that the sizes of the ``extreme clusters'' must be sufficiently close. 
Meanwhile, since $B - B' > 0$ and $B'-L > B'+Q = h(Q) > 0$, inequality \eqref{eq:LB} dictates that the ``neutral cluster'' size $m$ must be sufficiently large.
\end{remark}

The results in this section provide a systematic way to construct models and initial conditions that yield persistently oscillatory opinion dynamics. The following example demonstrates such a construction. 

\begin{figure}[t!]
\centering
\includegraphics[width=\textwidth]{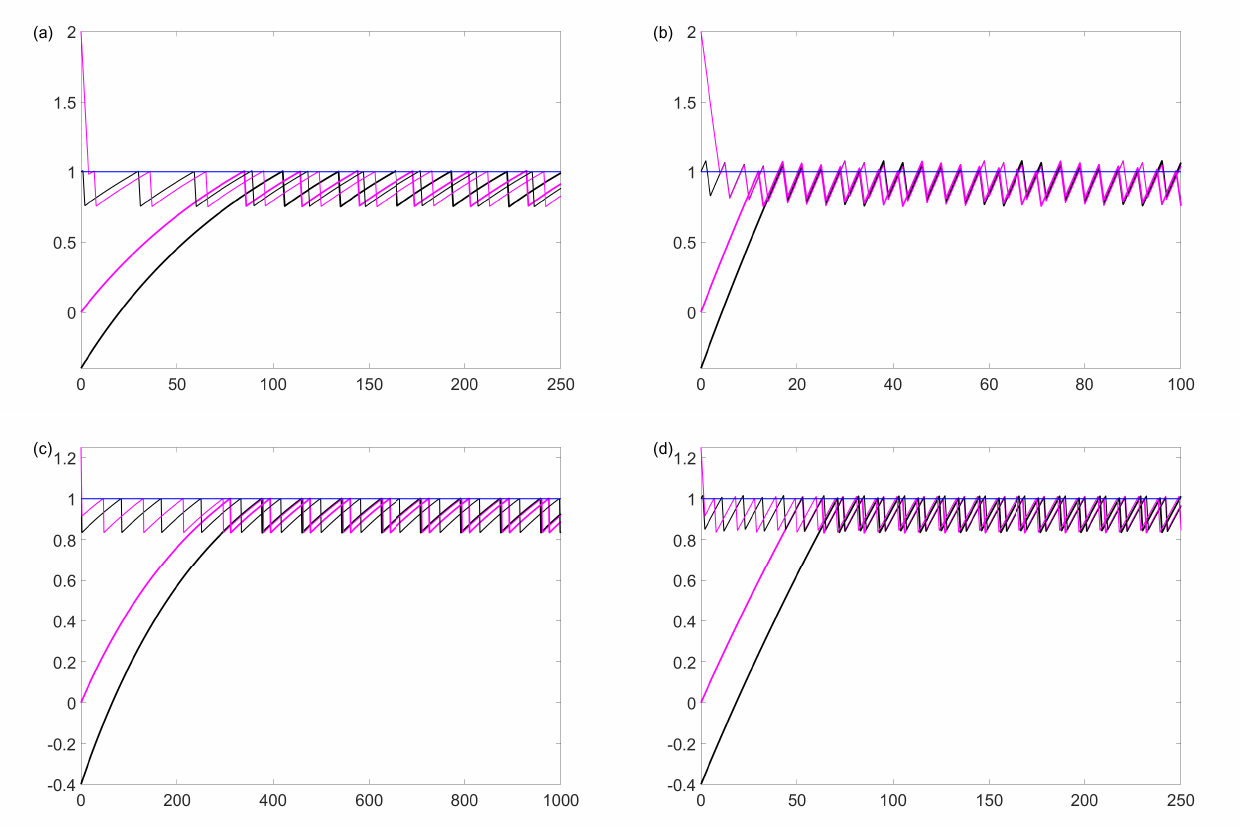}
\caption{Some numerical solutions to the system described in Example \ref{ex3}. Each panel comprises solutions given four distinct initial conditions. The horizontal line represents the critical opinion value $B=1$; every other line corresponds to a distinct initial opinion $x_0$ of the neutral cluster, showing the cluster's opinion value (vertical axis) evolving over a suitably large number of timesteps (horizontal axis). Opinions of the extreme clusters remain constant at initial values $L$ and $R$, and are not shown. The Parameters: $R = 10$, and (a) $L = -4, \ell = 27, m = 63, r = 26$, $x_0 \in \{-0.4,0,1,2 \}$, (b) $L = -4, \ell = 27, m = 63, r = 36$, $x_0 \in \{-0.4,0,1,2 \}$, (c) $L = -7, \ell = 9, m = 39, r = 9$, $x_0 \in \{-0.4,0,1,1.25 \}$, (d) $L = -7, \ell = 9, m = 39, r = 10$, $x_0 \in \{-0.4,0,1,1.25 \}$.}
\label{fig1}
\end{figure}

\begin{example} \label{ex3}
Let the influence function be 
\begin{align}
g(x) = \frac{1}{\gamma x + 1} \quad \text{for } x \ge 0, 
\end{align}
where $\gamma > 0$ is a real parameter controlling the rate of decay of $g(x)$, satisfying Assumption \ref{as1}. 
Let the cut-off function be
\begin{align}
h(x) = \begin{cases} 12-3x & x \le 3, \\ 3 & x > 3, \end{cases}
\end{align}
so that $P = 3$ as per Assumption \ref{as2}. 
Then set the most extreme initial opinion $R = 10$, so that $B = 1$, $B' = -0.5$, and $Q = 3.5$. For all $L \in (-8,-4]$, we have $\max\{|L|,R\} \le 3 \min\{|L|,R\}$, $\max\{|L|,R\} < h(0)$, $|C| \le P$ and $h(|C|) < (R-L)/2$, satisfying Assumption \ref{as3}. 
Some example $L$ values and the resultant $C$, $h(|C|)$, $(R-L)/2$, $B''$ (defined in Lemma \ref{lemma1}) and $D$ (defined in Assumption \ref{as4}) are listed in Table \ref{table}.

Now we can set the influence decay parameter, $\gamma$, so that Assumption \ref{as4} holds. Since $f(x) = x/(\gamma x + 1)$ is differentiable for $x > 0$, with $f'(x) = 1/(\gamma x + 1)^2$ strictly decreasing, we have $d = f'(h(Q)) = f'(3) = 1/(3\gamma + 1)^2$. Any $\gamma \ge (\sqrt{8} - 1)/3$ ensures $D \ge d$ for every value of $D$ listed in Table \ref{table}. For convenience, we fix $\gamma = 1$.

We have $R > |L| > Q$, satisfying one of the construction criteria in Theorem \ref{theorem1}, while requirements \eqref{eq:rlRL0}--\eqref{eq:LB} on the cluster sizes, $r,\ell$ and $m$, are listed in Table \ref{table2}, for each chosen value of $L$. According to Theorem \ref{theorem1}, any permissible combination of cluster sizes, together with the chosen $L$, $R$ and any given initial opinion $x_0 \in (B',B''] $ of the neutral cluster, is guaranteed to generate persistent oscillation of the neutral cluster.

\begin{table}[t!]
\centering
\begin{tabular}{|c|c|c|c|c|c|}
\hline
$L$ & $C$ & $h(|C|)$ & $(R-L)/2$ & $B''$ & $D$ \\  
\hline 
$-4$ & $3$ & $3$ & $7$ & $2$ & $1/3.5$ \\ 
\hline
$-5$ & $2.5$ & $4.5$ & $7.5$ & $1.75$ & $1/4$ \\ 
\hline
$-6$ & $2$ & $6$ & $8$ & $1.5$ & $1/5$ \\ 
\hline
$-7$ & $1.5$ & $7.5$ & $8.5$ & $1.25$ & $1/8$ \\ 
\hline
\end{tabular}
\caption{Some permissible values of the initial left-cluster opinion, $L$, together with some corresponding derived quantities, for Example \ref{ex3}.}
\label{table}
\end{table}

\begin{table}[t!]
\centering
\begin{tabular}{|c|c|c|c|}
\hline
$L$ & $\frac{(R-L)(r-\ell)}{2m} \le B'' - B$ & $\frac{r}{\ell} > \frac{f(B-L)}{f(R-B)}$ & $\frac{m}{\ell} \ge \frac{B'-L}{B-B'}$ \\  
\hline 
$-4$ & $r-\ell \le m/7$ & $r/\ell > 50/54$ & $m/\ell \ge 7/3$ \\ 
\hline
$-5$ & $r-\ell \le m/10$ & $r/\ell > 60/63$ & $m/\ell \ge 3$ \\ 
\hline
$-6$ & $r-\ell \le m/16$ & $r/\ell > 70/72$ & $m/\ell \ge 11/3$ \\ 
\hline
$-7$ & $r-\ell \le m/34$ & $r/\ell > 80/81$ & $m/\ell \ge 13/3$ \\ 
\hline
\end{tabular}
\caption{Conditions on cluster sizes $\ell,m$ and $r$ which, together with $R=10$ and the chosen $L$, guarantee persistent oscillation of the neutral cluster initialised in $(B',B'']$, for Example \ref{ex3}.}
\label{table2}
\end{table}

\begin{table}[t!]
\centering
\begin{tabular}{|c|c|c|c|c|}
\hline
$L$ & $\ell$ & $m$ & $r$ & $x_0$\\  
\hline 
$-4$ & $27$ & $63$ & $26,36$ & $-0.4,0,1,2$ \\ 
\hline
$-7$ & $9$ & $39$ & $9,10$ & $-0.4,0,1,1.25$ \\ 
\hline
\end{tabular}
\caption{Values of $L,\ell,m,r$ and $x_0$ used to numerically solve the model in Example \ref{ex3}.}
\label{table3}
\end{table}

In practice, one may find it convenient to first fix any value $\ell$, then $m$ such that $m/\ell \ge (B'-L)/(B-B')$, and finally $r$ such that the remaining inequalities hold. For concrete demonstrations, we present numerical solutions to the model given $L,\ell,r,m$ and $x_0$ values listed in Table \ref{table3}. We have chosen the smallest permissible $m$ for each $\ell$, then the smallest and largest permissible values of $r$, and four $x_0$ values for each combination of $\ell,m,r$. 

Numerical solutions presented in Figure \ref{fig1} support the analytical finding that the neutral cluster must undergo persistent oscillation for each of the parameter combinations in Table \ref{table3}. In each case, the neutral cluster indefinitely switches between moving towards $R$ and $L$; within each cycle, moving towards $R$ takes multiple steps and moving towards $L$ takes exactly one step. While moving towards $R$ under the influence of both $R$ and $L$, the neutral cluster's displacement per step is relatively small, compared to the one-step displacement towards $L$ caused by the sole influence of $L$. Each phase of a cycle takes the opinion value across the critical line at opinion value $B=1$.

\end{example}

\section{Discussions} \label{sec:disc}

The class of models introduced in this paper is characterised by two central properties: egocentrism and adaptation. For one, the weight assigned by an agent to neighbouring opinions is normalised by the number of agents within the agent's confidence interval. This assignment protocol ensures that no neighbour's weight exceeds the agent's self-weight, reflecting a form of egocentrism. The proof of the main theorem requires this egocentric normalisation to control the amount of movement undertaken by the neutral cluster, even if the theorem were still true under alternative normalisations. If neighbours' weights and the self weight were altogether normalised by their sum (a prevalent form of normalisation in the literature), the key steps \eqref{eq:xjplus1} and \eqref{eq:xjplus2}--\eqref{eq:xjplus4} in the proof would fail, but it remains possible that an alternative method could still establish the theorem, or some weakened form of the theorem. Investigating this possibility is beyond the scope of this paper. 

Adaptation of confidence bounds is generally a common feature of many bounded confidence models \cite{bernardo2024bounded}. The particular form of adaptation in this paper has previously been studied in \cite{stokes2022extremism}, which established the existence of periodic opinion dynamics under a model that is a special case of the class considered here. The opinion value $0$ is designated neutral, and every agent adjusts their confidence bound depending on how far away their opinion is from the neutral position. As one's opinion becomes more extreme (farther from neutral), the confidence bound shrinks (or at least it does not expand). This adaptation invites the interpretation that agents with more radical views are less tolerant to views different from theirs. 

To facilitate opinion oscillation, a three-cluster initial condition is imposed, and certain constraints on the system have been shown to ensure that two of the clusters hold their opinions fixed while the third persistently oscillates within some interval between the two extremes. One of the two fixed opinions is required to be more extreme than the other, in the sense that it is farther from $0$. The arithmetic mean of the two extreme opinions  plays a significant role, as the mechanism behind the oscillation exploits the non-zero difference between this ``centric opinion'' and the neutral opinion. The neutral position is where agents allow the broadest range of opinions to influence them, while the centric position is where agents are equidistant to both extremes. When the neutral cluster's opinion is sufficiently close to $0$, they are influenced by both extreme views. Because the system is carefully set up so that the more extreme cluster causes a larger opinion displacement, the neutral cluster moves towards that extreme. When the neutral cluster's opinion is sufficiently far from $0$, its confidence bound has shrunken to such an extent that the more extreme view becomes cut off, no longer exerting influence. The neutral cluster, still under the influence of the less extreme view because the separation between them is still sufficiently small, switches direction of movement. The main theorem establishes that this sequential switching of direction is persistent in a formally-defined sense.

This paper has established a class of egocentric adaptive bounded confidence models, defined by a pair of influence and cut-off functions satisfying certain constraints, such that a certain form of three-cluster initial condition yields persistently oscillatory opinion dynamics of the neutral cluster. The existence of such solutions is proven constructively, using elementary methods that control the movements of the neutral cluster, ensuring it sequentially switches between moving towards one extreme and the other. 
The scope of the paper is limited to the existence result, as stability of the oscillations has not been examined, and how the oscillation characteristics depend on model parameters has not been investigated. In a follow-up study, we will examine the perturbative stability of oscillatory solutions in these systems, and characterise the oscillations by estimating their generalised period and amplitude. As a stepping stone towards stronger results, this paper provides an oscillation-sustaining mechanism that may be extended to study multi-cluster oscillations or models with heterogeneous control functions. Such a programme of work, developing an analytical framework to understand multi-agent oscillatory behaviour within the bounded confidence paradigm, could potentially enrich the mathematical foundations of opinion dynamics models and broaden their applications in sociology, ecology, and control.

\section*{Declaration of generative AI and AI-assisted technologies in the manuscript preparation process}

During the preparation of this work, the author used GPT5.6 Sol (OpenAI) to critically review manuscript drafts, with its remit limited to checking mathematical arguments and identifying logical and expository weaknesses. After using this tool/service, the author reviewed and edited the content as needed and takes full responsibility for the content of the published article.


\begin{thebibliography}{10}

\bibitem{deffuant2000mixing}
Guillaume Deffuant, David Neau, Frederic Amblard, and G{\'e}rard Weisbuch.
\newblock Mixing beliefs among interacting agents.
\newblock {\em Advances in Complex Systems}, 3(01n04):87--98, 2000.

\bibitem{krause2000discrete}
Ulrich Krause.
\newblock A discrete nonlinear and non-autonomous model of consensus formation.
\newblock {\em Communications in Difference Equations}, 2000:227--236, 2000.

\bibitem{hegselmann2002opinion}
Rainer Hegselmann and Ulrich Krause.
\newblock Opinion dynamics and bounded confidence: models, analysis and simulation.
\newblock {\em The Journal of Artificial Societies and Social Simulation}, 5(3):2, 2002.

\bibitem{hegselmann2015opinion}
Rainer Hegselmann and Ulrich Krause.
\newblock Opinion dynamics under the influence of radical groups, charismatic leaders, and other constant signals: A simple unifying model.
\newblock {\em Networks and Heterogeneous Media}, 10(3):477--509, 2015.

\bibitem{douven2021mis}
Igor Douven and Rainer Hegselmann.
\newblock Mis-and disinformation in a bounded confidence model.
\newblock {\em Artificial Intelligence}, 291:103415, 2021.

\bibitem{wan2018opinion}
Yan Wan, Baojun Ma, and Yu~Pan.
\newblock Opinion evolution of online consumer reviews in the e-commerce environment.
\newblock {\em Electronic Commerce Research}, 18(2):291--311, 2018.

\bibitem{pilyugin2019opinion}
Sergei~Yu. Pilyugin and Marco~C. Campi.
\newblock Opinion formation in voting processes under bounded confidence.
\newblock {\em Networks and Heterogeneous Media}, 14(3):617, 2019.

\bibitem{motsch2014heterophilious}
Sebastien Motsch and Eitan Tadmor.
\newblock Heterophilious dynamics enhances consensus.
\newblock {\em SIAM Review}, 56(4):577--621, 2014.

\bibitem{gong2023crowd}
Xiaoqian Gong, Michael Herty, Benedetto Piccoli, and Giuseppe Visconti.
\newblock Crowd dynamics: Modeling and control of multiagent systems.
\newblock {\em Annual Review of Control, Robotics, and Autonomous Systems}, 6(1):261--282, 2023.

\bibitem{proskurnikov2018tutorial}
Anton~V. Proskurnikov and Roberto Tempo.
\newblock A tutorial on modeling and analysis of dynamic social networks. part {II}.
\newblock {\em Annual Reviews in Control}, 45:166--190, 2018.

\bibitem{mcpherson2001birds}
Miller McPherson, Lynn Smith-Lovin, and James~M. Cook.
\newblock Birds of a feather: Homophily in social networks.
\newblock {\em Annual Review of Sociology}, 27(1):415--444, 2001.

\bibitem{blondel2009krause}
Vincent~D. Blondel, Julien~M. Hendrickx, and John~N. Tsitsiklis.
\newblock On krause's multi-agent consensus model with state-dependent connectivity.
\newblock {\em IEEE Transactions on Automatic Control}, 54(11):2586--2597, 2009.

\bibitem{bhattacharyya2013convergence}
Arnab Bhattacharyya, Mark Braverman, Bernard Chazelle, and Huy~L. Nguyen.
\newblock On the convergence of the {H}egselmann-{K}rause system.
\newblock In {\em Proceedings of the 4th Conference on Innovations in Theoretical Computer Science}, pages 61--66, 2013.

\bibitem{chen2017opinion}
Xi~Chen, Xiao Zhang, Yong Xie, and Wei Li.
\newblock Opinion dynamics of social-similarity-based {H}egselmann-{K}rause model.
\newblock {\em Complexity}, 2017(1):1820257, 2017.

\bibitem{morarescu2010opinion}
Irinel-Constantin Morarescu and Antoine Girard.
\newblock Opinion dynamics with decaying confidence: Application to community detection in graphs.
\newblock {\em IEEE Transactions on Automatic Control}, 56(8):1862--1873, 2011.

\bibitem{li2025bounded}
Grace~J. Li, Jiajie Luo, and Mason~A. Porter.
\newblock Bounded-confidence models of opinion dynamics with adaptive confidence bounds.
\newblock {\em SIAM Journal on Applied Dynamical Systems}, 24(2):994--1041, 2025.

\bibitem{bernardo2022finite}
Carmela Bernardo, Claudio Altafini, and Francesco Vasca.
\newblock Finite-time convergence of opinion dynamics in homogeneous asymmetric bounded confidence models.
\newblock {\em European Journal of Control}, 68:100674, 2022.

\bibitem{ghaderi2014opinion}
Javad Ghaderi and Rayadurgam Srikant.
\newblock Opinion dynamics in social networks with stubborn agents: Equilibrium and convergence rate.
\newblock {\em Automatica}, 50(12):3209--3215, 2014.

\bibitem{chazelle2016inertial}
Bernard Chazelle and Chu Wang.
\newblock Inertial {H}egselmann-{K}rause systems.
\newblock {\em IEEE Transactions on Automatic Control}, 62(8):3905--3913, 2017.

\bibitem{cheng2019opinion}
Chun Cheng and Changbin Yu.
\newblock Opinion dynamics with bounded confidence and group pressure.
\newblock {\em Physica A: Statistical Mechanics and Its Applications}, 532:121900, 2019.

\bibitem{palermo2024spontaneous}
Giovanni Palermo, Anna Mancini, Antonio Desiderio, Riccardo Di~Clemente, and Giulio Cimini.
\newblock Spontaneous opinion swings in the voter model with latency.
\newblock {\em Physical Review E}, 110(2):024313, 2024.

\bibitem{cristiani2021all}
Emiliano Cristiani, Marta Menci, Marco Papi, and L{\'e}onard Brafman.
\newblock An all-leader agent-based model for turning and flocking birds.
\newblock {\em Journal of Mathematical Biology}, 83(4):45, 2021.

\bibitem{lorenz2005stabilization}
Jan Lorenz.
\newblock A stabilization theorem for dynamics of continuous opinions.
\newblock {\em Physica A: Statistical Mechanics and Its Applications}, 355(1):217--223, 2005.

\bibitem{blondel2005convergence}
Vincent~D. Blondel, Julien~M. Hendrickx, Alex Olshevsky, and John~N. Tsitsiklis.
\newblock Convergence in multiagent coordination, consensus, and flocking.
\newblock In {\em Proceedings of the 44th IEEE Conference on Decision and Control}, pages 2996--3000. IEEE, 2005.

\bibitem{moreau2005stability}
Luc Moreau.
\newblock Stability of multiagent systems with time-dependent communication links.
\newblock {\em IEEE Transactions on Automatic Control}, 50(2):169--182, 2005.

\bibitem{stokes2022extremism}
Beth~M. Stokes, Samuel~E. Jackson, Philip Garnett, and Galane Luo.
\newblock Extremism, segregation and oscillatory states emerge through collective opinion dynamics in a novel agent-based model.
\newblock {\em The Journal of Mathematical Sociology}, 48(1):42--80, 2024.

\bibitem{bernardo2021heterogeneous}
Carmela Bernardo, Francesco Vasca, and Raffaele Iervolino.
\newblock Heterogeneous opinion dynamics with confidence thresholds adaptation.
\newblock {\em IEEE Transactions on Control of Network Systems}, 9(3):1068--1079, 2022.

\bibitem{zabarianska2024opinion}
Iryna Zabarianska and Anton~V. Proskurnikov.
\newblock Opinion dynamics with set-based confidence: Convergence criteria and periodic solutions.
\newblock {\em IEEE Control Systems Letters}, 8:2373--2378, 2024.

\bibitem{bernardo2024bounded}
Carmela Bernardo, Claudio Altafini, Anton Proskurnikov, and Francesco Vasca.
\newblock Bounded confidence opinion dynamics: A survey.
\newblock {\em Automatica}, 159:111302, 2024.

\end{thebibliography}
\end{document}